\documentclass[reqno]{amsart}

\usepackage[fontsize=10.5 pt]{scrextend}
\usepackage[T1]{fontenc}
\usepackage{pgf,pgfarrows,pgfnodes,pgfautomata,pgfheaps,pgfshade,hyperref, amssymb}
\usepackage{amssymb}
\usepackage{tikz-cd}
\usepackage{amsmath}

\usepackage[english]{babel}
\usepackage[capitalize]{cleveref}
\usepackage{mathtools}
\usepackage[colorinlistoftodos]{todonotes}
\usepackage{soul}
\usepackage[utf8]{inputenc} 
\usepackage[T1]{fontenc}
\usepackage[normalem]{ulem}

\usepackage{tikz}
\usetikzlibrary{arrows}

\usepackage{xcolor}

\usepackage{faktor}
\usepackage{xfrac}

\usepackage{enumerate}
\usepackage{comment}

\def\R{{\mathbb R}}
\def\Z{{\mathbb Z}}

\def\Q{{\mathbb Q}}
\def\N{{\mathbb N}}

\def\T{{\mathbb T}}

\hypersetup{
    colorlinks,
    linkcolor={blue!30!black},
    citecolor={green!50!black},
    urlcolor={blue!80!black}
}

\usepackage{mathrsfs} 
\usepackage{dsfont}

\usepackage{graphicx} 

\newtheorem{theorem}{Theorem}[section]
\newtheorem{proposition}[theorem]{Proposition}

\newtheorem{question}[theorem]{Question}

\newcounter{thmcounter}

\newcounter{introthmcounter}

\theoremstyle{definition}

\newtheorem*{definition*}{Definition}
\newtheorem*{question*}{Question}
\newtheorem*{remark*}{Remark}

\newcounter{proofcount}
\AtBeginEnvironment{proof}{\stepcounter{proofcount}}

\theoremstyle{plain}
\newtheorem*{namedthm}{\namedthmname} 

\makeatletter
\newenvironment{named}[2]{%
  \def\namedthmname{#1}
  \begin{namedthm}[#2]%
  \def\@currentlabelname{#1}
}{%
  \end{namedthm}%
}
\makeatother

\makeatletter
\def\section{\@startsection{section}{1}%
  \z@{.5\linespacing\@plus.7\linespacing}
{.8\baselineskip}%
  {\normalfont\fontsize{11}{13}\centering\bfseries}%
}

\makeatletter
\def\subsection{\@startsection{subsection}{2}%
  \z@{.4\linespacing\@plus.7\linespacing}
{.6\baselineskip}%
  {\normalfont\centering\bfseries}%
}

\makeatletter                  
\@addtoreset{claim}{proofcount}
\makeatother

\theoremstyle{remark}

\newtheorem{example}[theorem]{Example}
\newtheorem{remark}[theorem]{Remark}

\renewcommand{\d}{~\mathrm{d}}
\def\N{{\mathbb N}}

\title{Disjointness in ergodic theory and lack of
common factors}
\author{Ioannis Kousek}
\address{Department of mathematics, University of Warwick}
\email{ioannis.kousek@warwick.ac.uk}
\date{}

\begin{document}

\begin{abstract}
\small{We provide criteria for the existence of 
finite rotation factors -- but also more generally, 
any discrete spectrum system -- for a self-joining of 
a given system. We can find many systems satisfying 
these criteria that have several dynamical 
properties, e.g., rigid, weak mixing, strong mixing 
and zero entropy. 

This allows us to find disjoint, zero entropy measure 
preserving 
systems $(X,\mu,T)$ and $(Y,\nu,S)$ for which both 
the 
maximal $T$-factor of $S$ and the maximal $S$-factor 
of $T$ are non-trivial, answering a question of de la 
Rue. We moreover consider the analogous problem for 
a form of disjointness of higher orders.
Our findings also suggest some new questions, 
which in turn are connected to the outstanding 
problem of whether all weakly mixing and zero entropy 
systems are pairwise independently determined. 
}
\end{abstract}

\maketitle
\tableofcontents

\section{Introduction}

\subsection{A very brief introduction to disjointness}

In his foundational work \cite{Fur_67}, Furstenberg 
introduced the very influential notions of \textit{disjointness} in 
ergodic theory and -- albeit implicitly -- \textit{joinings} of measure-preserving systems. 

Throughout, a measure preserving system, or system for short, will be a quadruple $(X,\mathcal{B},\mu,T)$, where $X$ is a compact metric space, $\mu$ is a Borel probability measure and $T$ is an automorphism that preserves $\mu$, meaning that $T_{*}\mu=\mu$.
Following traditional 
convention, throughout this article we will frequently 
refer to systems using letters $X,Y,Z$ or $T,S,R$.

Given two systems $X$ and $Y$, we 
say that $Y$ is a \textit{factor} of $X$, or that $X$ is an \textit{extension} of $Y$, if there is a 
measurable map $\phi:X\to Y$ such that 
$\phi_{*}\mu_X=\mu_Y$ and 
$T_Y\circ \phi=\phi \circ T_X$, $\mu_X$-almost 
everywhere. We will frequently refer to a factor map 
as a \textit{homomorphism} and write $X\xrightarrow[]{\phi} Y$. If such a homomorphism is in addition invertible, and the inverse is measurable, we call it an \textit{isomorphism} and the two systems \textit{isomorphic}. 

One can also define the 
\textit{direct product} of two systems $X$ and $Y$ as 
their common extension $(X\times Y,\mathcal{F}_X\otimes \mathcal{F}_Y,\mu\otimes \nu, T\times S)$. 
Considering factors and direct products of systems can 
be thought of as natural operations in ergodic theory. 

Thus, in analogy with arithmetic, Furstenberg put 
forth two properties that could potentially capture 
when two systems $T$ and $S$ are `relatively prime'. 

\smallskip

\textbf{Property 1.} $T$ and $S$ have no common factor except from the trivial one-point system. 

\smallskip

\textbf{Property 2.} Each time $T$ and $S$ appear as factors of some system through respective factor maps $\pi_T$ and $\pi_S$, then $T\times S$ also appears as a factor through a homomorphism $\pi_{T\times S}$ such that $\pi_X\circ \pi_{T\times S}=\pi_T$ and $\pi_Y\circ \pi_{T\times S}=\pi_S$, where $\pi_X$, $\pi_Y$ are the coordinate projections in the Cartesian product $X\times Y$. 

\smallskip 

Property 2 morally says that if $T$ and $S$ 
both appear as factors of a third system, then so 
does their direct product. However, it is strictly 
stronger than that because, for example, there are 
systems $T$ which are isomorphic to the direct 
product $T\times T$.

Furstenberg defined disjointness via Property 2 as the one most convenient for applications, so 
that $T$ and $S$ are disjoint when they satisfy this
property; this is denoted as $T\perp S$. An 
alternative definition is given through joinings. 
Given two systems $(X,\mu,T)$ and $(Y,\nu,S)$ a 
joining of them is a probability measure $\lambda$ on 
$X\times Y$ that is $(T\times S)$-invariant and whose 
marginals on $X$ and $Y$ are $\mu$ and $\nu$, 
respectively. We denote the set of joinings of $X$ and 
$Y$ by $J(X,Y)$ or $J(T,S)$. It should be clear that $J(X,Y)$ is never empty, as it always contains the product measure $\mu\otimes \nu$. Then, Property 2 can be realized as the fact that the product measure is the only joining. In other words,
$$T\perp S \iff J(T,S)=\{\mu\otimes \nu\}.$$
 
It is implicit in Furstenberg's work that Property 2 
implies Property 1, but he also proposed the following two problems. 

\smallskip

\textbf{Problem A.} If two systems have no common non-trivial factor, are they disjoint? Namely, does Property 1 imply Property 2?

\smallskip

\textbf{Problem B.} Does $X\perp Y_1$ and $X\perp Y_2$ 
imply $X\perp Y_1\times Y_2$?

\smallskip

The first of these problems has since been famously 
resolved by Rudolph \cite[Example 5]{Rudolph_MSJ},
showing that 
the analogy with arithmetic is in practice limited.

However, it is fair to assume that Furstenberg meant 
to state Problem B for systems outside the discrete 
spectrum class; i.e. excluding straightforward 
counterexamples (this is also discussed in \cite{king_order_4_implies_infinite}). In that sense, Problem B is still
open. Indeed, it is not clear whether a 
counterexample 
to Problem B by weakly mixing and more specifically, 
weakly mixing and zero entropy systems, can exist -- for what it's worth, we believe it does. 
Such an example would have very interesting 
applications. For reference, we state this problem 
now and return to it in Section \ref{PID section 1}. 

\begin{question}\label{Problem B for weak mixing}
Do there exist weakly mixing and zero entropy systems $X,Y_1,Y_2$ such that $X\perp Y_1$ and $X\perp Y_2$, but $X\not\perp Y_1\times Y_2$? 
\end{question}

\subsection{The fundamental lemma of non-disjointness}

Rudolph's aforementioned example resolving 
Furstenberg's Problem A showed that two 
systems can be non-disjoint, i.e. admit a non-trivial 
joining, without having a non-trivial common factor. 
This striking example left more perplexing the 
question of determining what common structure between 
two systems is actually forced by the existence of 
non-trivial joinings.

It is by now well-known that if two systems 
are not disjoint, then both admit non-trivial common  
factors with countable\footnote{Throughout, \textit{countable} refers to either finite or countably infinite.} self-joinings of each other. 
This result has been referred to as the 
\textit{fundamental lemma of non-disjointness} and 
first appeared explicitly in \cite{GlaThouWeiss_2000} and \cite{LemParThou_2000} (we also found this result implicit in the proof of \cite[Theorem 6]{thouvenot_survey}). To state it 
precisely we introduce some auxiliary notation.

Given two systems $T,S$, we let $\mathcal{F}_{T}(S)$ denote the \textit{$T$-factor of $S$}, which is the maximal common factor of $S$ with some countable self-joining of $T$. For the existence of this factor see for example \cite[Section 3.4]{delaRue_survey}. The terminology was introduced in \cite{weak_disjointness}. 

\begin{theorem}[{\text{Fundamental lemma of non-disjointness}}]\label{non-disjointness theorem}
Suppose $T\not\perp S$. Then, both $\mathcal{F}_T(S)$ and $\mathcal{F}_S(T)$ are non-trivial.     
\end{theorem}

This prompted de la Rue to ask the following question
towards a converse to Theorem \ref{non-disjointness theorem}. 

\begin{question}[{\text{cf.} \cite[Question 3.10]{delaRue_survey}}]\label{de la rue question}
Do there exist disjoint systems $T,S$ such that both 
$\mathcal{F}_T(S)$ and $\mathcal{F}_S(T)$ are 
non-trivial?    
\end{question}

Throughout, we denote the trivial one-point system as $\{\text{Id}\}$.
If the answer to the last question were negative, together 
with Theorem \ref{non-disjointness theorem}, this 
would imply the following characterization of 
disjointness:

\begin{equation}\label{wishful disjointness characterization}
T\perp S \iff \mathcal{F}_T(S)=\{\text{Id}\}\ \text{or}\ \mathcal{F}_S(T)=\{\text{Id}\}.    
\end{equation}

\subsection{New results}

Unfortunately, this elegant characterization does not 
hold, as we can provide a positive answer to Question 
\ref{de la rue question}.

Indeed we can even produce an example of two 
disjoint, zero entropy systems, for which 
\eqref{wishful disjointness characterization} fails.  

An alternative answer to this 
question can actually be extracted from an argument 
in \cite{double_disjointness}, but one of the systems 
there is a product of a Bernoulli shift with a finite 
rotation, and so it has positive entropy. A more detailed discussion about this is given in Section \ref{connection to double_disjointness}.

\begin{theorem}\label{0 entropy non-trivial F_S(T), F_T(S)_intro}
There exist disjoint zero entropy systems $(X,\mu,T)$, 
$(Y,\nu,S)$ such that both the maximal $S$-factor of 
$T$ and the maximal $T$-factor of $S$ are non-trivial. 
\end{theorem}

One can actually prove that 
\eqref{wishful disjointness characterization} is 
true, when one of the systems has 
\textit{minimal self-joinings}, or is
\textit{simple} (these conditions roughly mean that 
the system has only the `obvious' self-joinings), and 
the other is ergodic. We do not 
provide the details of the argument here, but they 
can be found in \cite[Proposition 1.6]{Kousek}.

The main result that allows us to construct a variety
of examples satisfying the conditions of Theorem 
\ref{0 entropy non-trivial F_S(T), F_T(S)_intro} is 
the following. Insted of using the notation $J(T,T)$ 
for the set of two-fold self-joinings of a system, we 
denote it by $J_2(T)$. The subset of ergodic self-joinings is denoted by $J_2^{e}(T)$ and we use 
similar notation, $J_m(T),J_m^{e}(T)$, for $m$-fold 
self-joinings and $m$-fold ergodic self-joinings 
respectively, where $m\in \N\cup \{\infty\}$. When $m=\infty$ we refer to countable self-joinings. 

\begin{theorem}\label{criteria for rotation factors_intro}
Let $(X,\mu,T)$ be a measure preserving system.
If  $J_2^{e}(T^n)\setminus J_2^{e}(T)\neq \emptyset$, for some 
$n\in \N$, 
then there
exists some $k|n$, $k>1$, and a joining 
$\lambda\in J_2(T)$ so that the rotation on $k$ 
points 
is a factor of $(X\times X, \lambda,T\times T)$.     
\end{theorem}

Theorem \ref{criteria for rotation factors_intro} is 
of independent interest and it turns out that its 
proof is rather elementary.

For the applications we care 
about in the present work, it is also crucial that we 
can provide a wide range of examples of systems that 
satisfy the assumptions in the theorem. To this end, for 
essentially any dynamical property that is preserved 
under products and taking roots\footnote{An $n$-th 
root of 
a system $T$ is a system $S$ such that $S^n=T$.}, we 
show that there exist systems with this property and 
for which Theorem \ref{criteria for rotation factors_intro} applies. Hence, we can find weakly mixing, strongly 
mixing or weakly mixing and rigid systems, and any of 
the aformentioned in the class of zero entropy,
systems, some 
self-joining of which contains finite rotations as 
factors. In fact, we only need to consider two-fold 
self-joinings.

Observe that any 
weakly mixing zero entropy system is disjoint from
any rotation (see \cite{Fur_67}), and thus we ask to 
what extend can we 
generalize this behaviour.

\begin{question}\label{weak mixing disjoint factor_intro}
Can we find a weakly mixing and zero entropy system $T$
for which there is a self-joining $(T^{\otimes \N},\lambda)$ 
that admits a weakly mixing and zero entropy factor $S$ that is disjoint from $T$?  
\end{question}

We conjecture that the answer to Question 
\ref{weak mixing disjoint factor_intro} is positive, 
already with some two-fold self-joining of $T$. 
As evidence in this direction we provide in Section 
\ref{any rotation factor} an alternative (with respect to the arguments of Section \ref{main proofs}) way to 
construct examples of self-joinings of weakly mixing 
and zero entropy systems that contain irrational 
rotation factors. We also lay out a possible route to 
finding weak mixing factors inspired from this 
argument.

In Section \ref{many questions section} we expand on 
this direction and propose several related questions, 
but also recall some old ones, which ultimately 
connect to the classical problem on pairwise independently determined (PID) processes in ergodic theory, which we formulate precisely in Question \ref{PID question}.\footnote{Question \ref{weak mixing disjoint factor_intro} was also mentioned to us by T. de la Rue, who even suggested it is possibly connected to the PID problem, which ultimately led to the writing of Sections \ref{PID section 1}, \ref{PID section 2} and \ref{PID section 3}.}

We conjecture that the answer to the following restricted version of Question \ref{de la rue question} for weakly mixing and zero entropy systems is also positive. 

\begin{question}\label{de la rue question for weakly mixing_INTRO}
Do there exist disjoint, weakly mixing and zero entropy systems $T,S$, such that both $\mathcal{F}_T(S)$ and $\mathcal{F}_S(T)$ are non-trivial?     
\end{question}

Indeed, we believe that an appropriate proof of 
Question \ref{weak mixing disjoint factor_intro} 
should be general enough to produce examples answering Question \ref{de la rue question for weakly mixing_INTRO}, much like Theorem \ref{criteria for rotation factors_intro} will be used below to prove Theorem \ref{0 entropy non-trivial F_S(T), F_T(S)_intro}.

\medskip

An extended version of this article (one which is not 
intended for publication) can be found in the 
author's personal website \cite{Kousek}. That version 
contains an additional section with some problems of 
a different flavour which we did not explore 
sufficiently in order to be included here. It also 
contains some details of various facts used freely 
here, which should be familiar to aficionados, but a 
newcomer -- as the author was a year ago -- would 
appreciate. Finally, 
the interested reader can find there some more 
historic background on the topic, as well 
as a section of many equivalent definitions of 
disjointness, most of which, although apparently not
all, have appeared somewhere in the literature.

\medskip

{\bf Acknowledgements:} I am thankful to Tim Austin
for providing constructive feedback that led to a 
major revision of and improvement from an earlier 
draft, and for suggesting a viewpoint of Theorem \ref{criteria for rotation factors_intro} which matured into the results of Section \ref{any rotation factor}. 
I am also grateful to Thierry de la Rue for a careful 
reading of the manuscript and for noticing a gap 
in one of the proofs in Section \ref{PID section 3}. 
Finally, thanks to Mariusz Lema\'nczyk for suggesting 
a useful reference, and to all three for taking an 
interest in this work. 

My research is supported by EPSRC through Joel 
Moreira's Frontier Research Guarantee grant, ref. 
EP/Y014030/1.

\medskip

{\bf AI disclosure:}
Different versions of 
ChatGPT plus were used to proofread different parts 
of drafts of the paper. One suggested 
the reference \cite{double_disjointness} in relation 
to Question \ref{de la rue question}, which led 
to the writing of Section 
\ref{connection to double_disjointness}, another 
suggested an implication in the diagram of 
Section \ref{PID section 3} and Proposition 
\ref{double disjointness for weakly mixing},
and a final one 
indicated minor mathematical mistakes.

\section{Proofs of main results}\label{main proofs} 

\subsection{Self-joinings with rotation factors}\label{self joinings with rotation factors} 

We begin with the proof of Theorem 
\ref{criteria for rotation factors_intro}, which is 
the main observation that allows us to construct 
joinings with a priori unexpected structure, given a 
system that satisfies a simple condition. 

\begin{named}{Theorem \ref{criteria for rotation factors_intro}}
{}
Let $(X,\mu,T)$ be a measure preserving system.
If $J_2^e(T^n)\setminus J_2(T)\neq \emptyset$, for 
some $n\in \N$, then there
exists some $k|n$, $k>1$, and a joining 
$\lambda\in J_2(T)$ so that the rotation on $k$ 
points is a factor of $(X\times X, \lambda,T\times T)$.     
\end{named}

\begin{proof}
Suppose $\rho\in J^e_2(T^n)\setminus J_2(T)$. In 
particular, $\rho$ is a $(T\times T)^n$-ergodic, but not 
$(T\times T)$-invariant measure on $X\times X$, the 
marginals of which are both equal to $\mu$. Note 
that, if $\rho$ were $(T\times T)$-invariant it would
also be ergodic because any $(T\times T)$-invariant 
set is also $(T\times T)^n$-invariant. 

Observe that 
$$\lambda':=\frac{1}{n}\sum_{i=0}^{n-1} 
(T\times T)^i_{*}\rho$$
is a $(T\times T)$-invariant measure and 
both its marginals equal $\mu$. Moreover, all the 
measures $(T\times T)^i_{*}\rho$, $i=0,1,\ldots,n-1$, 
are ergodic with respect to $(T\times T)^n$. A 
classical fact then implies that any two of these 
measures either coincide or are mutually singular. 

We now consider the measure 
$$\lambda:=\frac{1}{k}\sum_{i=0}^{k-1} 
(T\times T)^i_{*}\rho,$$
where $k=\min\{i\geq 1: (T\times T)^{i}_{*}\rho=\rho\}$. Then, $k|n$ since $(T\times T)^{n}_{*}\rho=\rho$, and the ergodicity of $\rho$ under $(T\times T)^n$ implies that $\lambda\in J_2^e(T)$.  

The choice of $k$ forces the measures $(T\times T)^{i}_{*}\rho$, for $i=0,1,\ldots,k-1$, to be distinct, and thus mutually singular, so we may choose pairwise disjoint sets $A_0,A_1,\ldots,A_{k-1}$, with $(T\times T)^{i}_{*}\rho(A_i)=1$ and such that $\rho((T\times T)A_i\triangle A_{i+1})=0$. 

We finally define the factor map $\pi:(X\times X,\lambda,T\times T) \to (\Z/k\Z,u_k,R)$, where $u_k$ is the uniform measure and $R$ denotes the shift, via 
$\pi(x,y)=i$, if $(x,y)\in A_i$.
\end{proof}

\begin{remark}\label{prime rotation factor remark}
Some comments on this proof are as follows: 
\begin{enumerate}[(i)]
    \item When $n\in \mathbb{P}$, it 
follows by the proof that the factor is a rotation on 
$n$ points.  
    \item Of course, there is nothing special in the previous argument about two-fold self-joinings and the same proof works under the assumption $J_m^e(T^n)\setminus J_m^e(T)\neq \emptyset$, for any $m,n\in \N$.
    \item It might be worth observing that the joining 
$\lambda$ obtained in the proof satisfies $\lambda\in J_2^e(T)\setminus J_2^e(T^n)$.
    \item It seems that the ergodicity of $T^n$ is necessary; the ergodicity of $\rho$ is not, as we can reduce to this case by choosing an ergodic component of $\rho$ which is a joining, once $T^n$ is ergodic.   
\end{enumerate}
\end{remark}

The next obvious goal is to understand what examples 
of systems can be constructed that exhibit the 
behaviour of Theorem \ref{criteria for rotation factors_intro}. Namely, when are the conditions of Theorem \ref{criteria for rotation factors_intro} satisfied, i.e. 
\begin{equation}\label{T^n joining question}
\text{when does it hold that}\ J_2^e(T^n)\setminus J_2(T)\neq \emptyset,\ \text{for some}\ n\in \N?    
\end{equation}
Observe that it always holds that $J_2(T)\subseteq J_2(T^n)$, for $n\in \N$. 

Now, given an ergodic system $(X,\mu,T)$, it is 
natural to first consider the information we can 
obtain by studying the `obvious' erogidc 
self-joinings of $T$ and of its powers. These are the 
graph joinings given by isomorphisms between $T$ and 
itself and were first studied in \cite{ del_junco_1, del Junco_Rudolph, Rudolph_MSJ, veech}. More precisely, we let 
$$C(T)=\{S\in \text{Aut}(X,\mu,T): S\circ T=T\circ S\},$$
which is called the \textit{commutant} or \textit{centralizer} of $T$. Then, for $S\in C(T)$, any self-joining of $T$ determined via
$$\Delta_S(A\times B)=\mu(A\cap S^{-1}B)$$
is isomorphic to $T$ through $x\mapsto (x,Sx)$, and thus 
$\Delta_S\in J_2^e(T)$. Observe that $\{T^n:n\in \N\}\subset C(T)$. 

It turns out a natural sufficient condition for 
Question \ref{T^n joining question} is that there 
exists an automorphism $S$ on $(X,\mu)$ 
that commutes with $T^n$ but not $T$. More precisely, 
$$C(T)\subsetneq C(T^n)\implies J_2(T)\subsetneq J(T^n).$$

\begin{proposition}\label{commutators to joinings}
Suppose $(X,\mu,T)$ is a system such that, for some $n\in \N$, $T^n$ is ergodic and there is an automorphism 
$S$ of $(X,\mu)$ that commutes 
with $T^n$, but not with $T$. Then, 
there 
is a joining $\lambda\in J_2^e(T^n)\setminus J_2(T)$.
\end{proposition}

\begin{proof}
Under the assumptions of the proposition, we claim 
that $\Delta_S$, defined via 
$\Delta_S(A\times B)=\mu(A\cap S^{-1}B)$ for all 
$A,B\in \mathcal{B}$, is a self-joining of $T^n$ but 
not of $T$. The former is classical, and for the latter 
we observe that if $\Delta_S$ were $(T\times T)$-invariant, then in particular, we would have 
$$\mu(A\cap S^{-1}B)=\mu(T^{-1}A\cap S^{-1}(T^{-1}B)),$$
for all $A,B\in \mathcal{B}$. However, 
$$\mu(A\cap S^{-1}B)=\mu(T^{-1}A\cap T^{-1}(S^{-1}B)),$$
so the two equalities above would give that for all $B\in \mathcal{B}$, 
$$S^{-1}(T^{-1}B)=T^{-1}(S^{-1}B)\ \mod \mu.$$
Choosing a countable family of measurable sets that 
separates points in $X$, this would translate to $T\circ S=S\circ T$ $\mu$-almost everywhere, a contradiction.  
\end{proof}

We now proceed to provide conditions under 
which the assumptions of Proposition \ref{commutators to joinings} are satisfied. First, observe that $S\in C(T^n)\iff (S\circ T \circ S^{-1})^n=T^n.$
If moreover $S\notin C(T)$, this 
means that $T$ and $S\circ T\circ S^{-1}$ are 
distinct $n$-th roots of $T^n$. Conversely, suppose 
there is $R\neq T$ which is conjugate to $T$, i.e. 
$R=S\circ T\circ S^{-1}$, and such that $R^n=T^n$. 
Then, clearly $S\in C(T^n)\setminus C(T)$.   

In general this behaviour is easy to arrange. The key 
observation is that direct products of any given 
system are natural examples with large centralizers.

Start with any system $(Y,\nu,R)$ and consider its $n$-fold direct product $(X,\mu,Q)=(Y^n,\nu^{\otimes n},R^{\otimes n})$. Then, we consider two 
$\mu$-preserving transformations $T,S$ on $X$ defined 
as follows
$$T(x_1,\ldots,x_n)=(x_n,x_1,\ldots,x_{n-2},Rx_{n-1}),\ \text{for}\ x=(x_1,\ldots,x_n)\in X$$
and 
$$S(x_1,\ldots,x_n)=(x_n,x_1,\ldots,Rx_{n-2},x_{n-1}),\ \text{for}\ x=(x_1,\ldots,x_n)\in X.$$
It is clear that $T,S$ do not commute, unless 
$(Y,\nu,R)$ is trivial, and also that 
\begin{equation}\label{T^n=S^n}
T^n=S^n=Q=R^{\otimes n}.    
\end{equation}
Notice in particular that $S\in C(T^n)\setminus C(T)$ 
and $T\in C(S^n)\setminus C(S)$.

\begin{remark}\label{rigid,mixing examples of main result}
Crucially, it follows by \eqref{T^n=S^n} that if $R$ 
possesses any dynamical property that is preserved 
under direct products, then $Q$ will also have this 
property, and if it is further preserved under roots, 
then so will the systems $T,S$. It is not too 
difficult to see that weak mixing, 
strong mixing and either of those 
together with zero entropy, or weak mixing and 
rigidity are such properties. 
\end{remark}

\subsection{The proof of Theorem \ref{0 entropy non-trivial F_S(T), F_T(S)_intro}}

Here, now, is the proof of Theorem \ref{0 entropy non-trivial F_S(T), F_T(S)_intro}.

\begin{named}{Theorem \ref{0 entropy non-trivial F_S(T), F_T(S)_intro}}
{}
There exist disjoint zero entropy systems 
$(X,\mu,T)$, $(Y,\nu,S)$ such that both the maximal 
$S$-factor of $T$ and the $T$-factor of $S$ are non-trivial.    
\end{named}

\begin{proof}
Let $p,q\in \mathbb{P}$ be distinct primes. Then, by 
Proposition 
\ref{commutators to joinings} and Remarks \ref{prime rotation factor remark} and \ref{rigid,mixing examples of main result}, we find two weak mixing and zero entropy systems $(Y_1,\nu_1,S_1)$ and $(Y_2,\nu_2,S_2)$ such that a self-joining of $S_1$ has a rotation on $q$-points as a factor and a self-joining of $S_2$ has a rotation on $p$-points as a factor. 

By Remark \ref{rigid,mixing examples of main result} 
once again, 
we can further choose $S_1$ to be rigid and $S_2$ to 
be strongly mixing. In particular, $S_1\perp S_2$ 
(this can be deduced from 
\cite{fur_weiss_mildmixing}). 
Then, we let $T_1=S_1\times R_p$ and 
$T_2=S_2\times R_q$. It readily follows from Theorem \ref{criteria for rotation factors_intro} that $R_q\in \mathcal{F}_{T_1}(T_2)$ and that 
$R_p\in \mathcal{F}_{T_2}(T_1)$. Observe also that 
$h(T_1)=h(S_1)+h(R_p)=0$ and similarly $h(T_2)=0$, where $h(T)$ denotes the entropy of $T$. 

Finally, we claim that $T_1\perp T_2$. Indeed, let 
$\lambda\in J(T_1,T_2)$. Observe that the projection 
of $\lambda$ onto $Y_1 \times Y_2$ is a joining of 
$S_1$ with $S_2$ and by their disjointness it equals $\nu_1\otimes \nu_2$. The projection onto $\Z/p\Z\times \Z/q\Z$ is also trivial by disjointness of the finite rotations. Finally, $\lambda$ can then be viewed as a joining of $S_1\times S_2$, which is weakly mixing, and $R_p\times R_q$, a rotation, and thus it is the trivial product measure.
\end{proof}

An interesting observation is that for the systems of 
Theorem \ref{0 entropy non-trivial F_S(T), F_T(S)_intro} we
do not merely establish that the $T$-factor and 
$S$-factor of each is non-trivial, but we actually 
construct non-trivial factors of two-fold 
self-joinings. That is, we do not 
need to consider countably infinite self-joinings. On the other hand, all the known proofs of the fundamental lemma of non-disjointness (Theorem \ref{non-disjointness theorem}) use the full-strength of the $T$-factor, via a version of the 0-1 Law or the ergodic theorem. 

Our discussion in Section \ref{connection to double_disjointness} suggests that the latter is 
necessary, i.e. that there exist non-disjoint systems 
$T$ and $S$ for which no finite self-joining of $T$ 
contains a non-trivial common factor with $S$.
However, it might be the case that for 
some classes of disjoint systems, an analogue of 
Theorem \ref{0 entropy non-trivial F_S(T), F_T(S)_intro} 
still holds but can only be witnessed by looking at countable 
self-joinings.  

We say that two ergodic systems $T$ and $S$ are 
doubly-disjoint if any two-fold ergodic self-joining 
of $T$ is disjoint from any two-fold ergodic 
self-joining of $S$, 
and we denote this by $T\perp\perp S$. Considering 
the diagonal self-joinings, i.e. the trivial graph 
joinings, we see at once that $T\perp\perp S\implies T\perp S$. The following analogue of Question
\eqref{wishful disjointness characterization} then 
presents itself. The ergodicity assumption is used to 
avoid degenerate cases, but we believe the answer to 
still be negative, even for any higher order 
analogue. 

\begin{question}\label{double disjointness question}
Is it true that 
$$T\perp\perp S \implies \mathcal{F}_T(S)=\{\text{Id}\}\ \text{or}\ \mathcal{F}_S(T)=\{\text{Id}\}?$$
\end{question}

However, when restricted to weakly mixing systems, 
Question \ref{double disjointness question} admits a 
positive answer. 

\begin{proposition}\label{double disjointness for weakly mixing}
If $S$ is weakly mixing then 
$$T\perp \perp S \implies \mathcal{F}_S(T)=\{\text{Id}\}. $$
\end{proposition}

\begin{proof}
The proof uses several observations made in the 
proofs of Section \ref{PID section 3}.

Suppose $\mathcal{F}_S(T)$ is non-trivial and let $R$ 
be a non-trivial common factor of $T$ and some 
countable self-joining $(S^{\otimes \N},\lambda_{\infty})$. By the proof that Question \ref{weak mixing disjoint factor product joining} implies Question \ref{disjoint systems with non-disjointness from product}, we find $n\in \N$ such that $R\not \perp (S^{\otimes n},\lambda_n)$, for some joining $\lambda_n\in J_n(S)$. Let $n_0\in \N$ be minimal with this property. 

As $R$ is a factor of $T$ it follows by \cite[Proposition I.1]{Fur_67} that $T\not \perp (S^{\otimes n_0},\lambda_{n_0})$. Hence, as in the proof that Questions \ref{T factor J(S)} and \ref{T non-disjoint J(S)} are equivalent, we deduce that $(S\times S)\not \perp (T\times T,\sigma)$, for some joining $\sigma\in J_2(T)$. 

Since $S$ is weakly mixing, $S\times S$ is an ergodic two-fold self-joining of $S$. Using the ergodic decomposition of $\sigma$ and recalling that $T$ is assumed to be ergodic, we can find an ergodic self-joining $\sigma'\in J_2(T)$ such that $(S\times S)\not \perp (T\times T,\sigma')$, contradicting the assumption $T\perp \perp S$. 
\end{proof}

\subsection{An alternative construction}\label{any rotation factor}

The key result that enables us to construct weakly 
mixing and zero entropy systems the self-joinings of 
which admit finite rotation factors is Theorem 
\ref{criteria for rotation factors_intro}. Notice that the
proof of Theorem \ref{criteria for rotation factors_intro} 
simply considers an average of some non-trivial 
periodic orbit orbit in the space of Borel 
probability measures $\mathcal{P}(X\times X)$ 
under the induced action of $T\times T$. Of 
course, the point whose orbit we consider has some 
additional structure, namely, its projections are 
both equal to $\mu$. Such measures are called 
\textit{couplings}.

This suggests that in order to find more complex 
factors, say, for example, irrational rotations, we 
may try to consider an orbit on the space of 
self-couplings of $\mu$ which is parametrized by the 
torus, whereas the periodic orbit of period $k$ would 
be parametrized by $\Z/k\Z$. For convenience, we 
denote the self-couplings of $\mu$ by 
$\mathcal{C}_2(\mu)=\{\rho \in \mathcal{P}(X\times X): \rho_1=\rho_2=\mu\}$.

\begin{proposition}\label{criteria for irrational rotations}
Let $(X,\mu,T)$ be a measure-preserving system. 
Let $\alpha\in \R\setminus \Q$. Suppose there exists 
a family of couplings $(\rho_{t})_{t\in \T}$ in $\mathcal{C}_2(\mu)$ such that $(T\times T)_{*}\rho_t=\rho_{t+\alpha}$, for $m_{\T}$-a.e. $t\in \T$. Assume, in addition, there exists a measurable map $\pi:X\times X\to \T$ such that $\rho_t(\pi^{-1}(\{t\}))=1$ for $m_{\T}$-a.e. $t\in \T$. Then, the irrational rotation $R_{\alpha}$ is a factor of the self-joining $$\lambda=\int_{\T} \rho_t \d m_{\T}(t).$$
\end{proposition}

\begin{proof}
The proof is a routine, as one simply has to check that the map $\pi:(X\times X,\lambda)\to (\T,m_{\T})$ is the sought after factor map.

For example, to see that $\pi\circ (T\times T)=R_{\alpha}\circ \pi$, $\lambda$-a.e., one has to verify that this equality holds for $\rho_t$-a.e. $x\in X\times X$, for $m_{\T}$-a.e. $t\in \T$. To this end, let $t$ belong to the full measure set for which $\rho_{t}(\pi^{-1}(\{t\}))=1$, $\rho_{t+\alpha}(\pi^{-1}(\{t+\alpha\}))=1$, and $(T\times T)_{*}\rho_t=\rho_{t+\alpha}$. 

Then, 
$$1=(T\times T)_{*}\rho_t(\pi^{-1}(\{t+\alpha\}))=\rho_t((\pi\circ (T\times T))^{-1}(\{t+\alpha\})),$$
so that $\rho_t$-a.e. $x$ satisfies $\pi\circ (T\times T)(x)=R_{\alpha}(t)=R_{\alpha}\circ \pi(x).$
\end{proof}

The utility of this result lies not in its statement, 
which is rather obvious once one knows what to look 
for, but in our ability to construct lots of examples
of systems with this behavior. To do so, we will 
utilize a generic construction of Glasner \cite[Proposition 1.7]{quasifactors} using the language of quasi-factors, which was restated using different terminology in \cite[Example 5.6]{del Junco_Rudolph}. 

\begin{example}\label{example of irrational factor}
We begin with a weakly mixing and zero entropy system 
$(X,\mu,T)$ with the MSJ property (the latter is not really necessary in our case). Then, we choose a 
cocycle $\phi:X\to \T$ such that the group extension $T\times_{\phi} \T$, namely, $(X\times \T,\mu\otimes m,S)$ defined via 
$$S(x,y)=(Tx,\phi(x)+y),$$
is weakly mixing (see, for example, \cite[Section 6]{Glasner_Weiss}). The further group extension $R$ of $S$ defined via 
$$R(x,y,z)=(S(x,y),y+z)=(Tx,\phi(x)+y,y+z)$$
is also weakly mixing and has zero entropy 
(\cite[Proposition 1.7]{quasifactors}). To simplify notation, let $Y=X\times \T \times \T$ and $\nu=\mu\times m_{\T}\times m_{\T}$.

Then, del Junco and Rudolph consider (implicitly) the 
functions 
$F_1(x,y,z)=(x,y+\frac{1}{2},z)$ and $F_2(x,y,z)=(x,y+\frac{1}{2},z+\frac{1}{2})$ and
define the graph measures 
$$\lambda_1=\Delta_{F_1}=(\text{Id}\times F_1)_{*}\nu\ \text{and}\ \lambda_2=\Delta_{F_2}=(\text{Id}\times F_2)_{*}\nu.$$ 
It is easy to check that $R\circ F_1=F_2\circ R$, $R\circ F_2=F_1\circ R$ and thus $(R\times R)_{*}\lambda_1=\lambda_2$ and $(R\times R)_{*}\lambda_2=\lambda_1$. The joining in their case if $\lambda=\frac{1}{2}(\lambda_1+\lambda_2)$.

Given $\alpha\in \R\setminus \Q$ we want to create 
the conditions of Proposition \ref{criteria for irrational rotations}. To this end, we define $F_b(x,y,z)=(x,y+\alpha,z+b)$, for each $b\in \T$, and then the graph measures 
$$\lambda_b=\Delta_{F_b}=(\text{Id}\times F_b)_{*}\nu.$$
Note that $\lambda_b\in \mathcal{C}_2(\nu)$. Then, it it easy to check that $R\circ F_{b}=F_{b+\alpha}\circ R$ and thus $(R\times R)_{*}\lambda_b=\lambda_{b+\alpha}$.

We now simply have to consider the measurable 
function $\pi:Y\times Y\to \T$ given by 
$$\pi((x,y,z),(x',y',z'))=z'-z.$$
Then, we find ourselves in the conditions of Proposition \ref{criteria for irrational rotations} and in this case, because the integrants are graph joinings, it follows that $(Y\times Y,\lambda,R\times R)\cong (Y\times \T,\nu\times m_{\T},R\times R_{\alpha})$, with 
$$\lambda=\int_{\T}\lambda_x\ \d m_{\T}(x).$$
\end{example}


Finally we remark that one can extend this argument 
in order to construct weakly mixing and zero 
entropy systems for which every system of discrete 
spectrum can be realised as a factor of their self-joinings. 

In order to address Question \ref{weak mixing disjoint factor_intro} we believe the following starting point is promising: To prove that $(X,\mu,T)$, $(Y,\nu,S)$ are weakly mixing and 
zero entropy systems such that $S$ is a factor of 
some 2-fold self-joining of $T$, it suffices to construct 
\begin{itemize}
    \item a measurable map $y\mapsto F_y \in \text{Aut}(X,\mu)$, with $T\circ F_y=F_{Sy}\circ T$ and
    \item a measurable map $\pi:X\times X\to Y$ such that $\Delta_{F_y}(\pi^{-1}(\{y\}))=1$ for $\nu$-a.e. $y\in Y$,
\end{itemize} 
where $\Delta_{F_y}$ are the graph measures $(\text{Id}\times F_y)_{*}\mu$.
For then, the self-joining 
$$\lambda=\int_Y \Delta_{F_y}\ \d \nu(y) \in J_2(T)$$
will be isomorphic to $(X\times Y,\mu\times \nu,T\times S)$ via $\phi(x,y)=(x,F_yx)$ (in that case the map $\pi$ above will satisfy $\pi(x,F_yx)=y$).

This potential approach is seen to be even more
natural in light of considering the converse 
implication. Namely, suppose $T\perp S$ but $S$ is a 
factor of some $2$-fold self-joining, $(X\times X,\lambda,T\times T)$ of $T$. Then, we can disintegrate $\lambda$ over the factor $S$ as 
$$\lambda=\int_Y \lambda_y\ \d\nu(y).$$
Observe that $\lambda_y$ is a probability measure on 
$X\times X$ with marginals $\lambda_1=\lambda_2=\mu$ 
for almost every $y\in Y$, and in particular, it is a
coupling in $\mathcal{C}_2(\mu)$. By definition it must also hold that $(T\times T)_{*}\lambda_y=\lambda_{Sy}$ for almost every $y\in Y$.

This is also reminiscent of Glasner's quasi-factors 
definition, but instead of considering a measure on 
the space of all probability measures of $X$ we 
restrict to couplings of $(X,\mu)$. Apropos of this 
discussion we should also put this notion of 
quasi-factors in the more general context of our 
considerations. Glasner showed that any factor of a measure-preserving system $(X,\mu,T)$ can be realised as a quasi-factor of it and it follows by \cite[Theorem 1.2]{quasifactors_2} that every quasi-factor of $T$ can be realized as a factor of a countable self-joining of $T$.

Another approach that may be used to address Question \ref{weak mixing disjoint factor_intro} would utilise the machinery of Rokhlin extensions \cite{ Rokhlin_extensions_2, Rokhlin_extensions_3, Rokhlin_extensions}. In particular, some non-trivial 
modification of \cite[Theorem 4.1]{Rokhlin_extensions}, with a construction that boils down to finding a base transformation $T$ that is, for example, mildly mixing and the extension $T_{\phi}$ has uncountable spectrum, seems to suffice.

\section{Old and new questions}\label{many questions section}

\subsection{Connection to the PID problem}\label{PID section 1}

Our goal in this section is to formulate natural 
questions related to this work, and to connect those 
with the PID problem, which asks whether all weakly 
mixing and zero entropy systems are pairwise
independently determined. 

\begin{question}\label{PID question}
Does there exist a weakly mixing and zero entropy 
system $(X,\mu,T)$, that admits a three-fold joining 
$\lambda \in J_3(T)$ with $\lambda\neq \mu\otimes \mu \otimes \mu$ but $\lambda_{i,j}=\mu\otimes \mu$ for each $i\neq j,\ i,j\in \{1,2,3\}$?     
\end{question}

A celebrated result of Host \cite{Host} shows that
that the answer is negative for singular spectrum 
systems, via which he resolved Rokhlin's \cite{Rokhlin} (explicitly formulated by Halmos \cite{Halmos}) famous 
problem about mixing of higher orders for systems of 
singular spectrum. Kalikow \cite{Kalikow} resolved 
the same problem for rank-1 systems. For a 
comprehensive account of progress on Rokhlin's 
problem up to 2024, see \cite{Ryzhikov}.

\begin{remark}
Question \ref{PID question} has been formulated in this form by del Junco and Rudolph \cite{del Junco_Rudolph}.
It has been observed by King in 
\cite{king_order_4_implies_infinite} that a negative 
answer to Question \ref{PID question} would actually 
imply that pairwise independence in any joining of 
three weakly mixing transformations, at least one of 
which has zero entropy, implies independence. In
fact, King only considers the 
problem of whether any weakly mixing zero entropy 
transformation is \textit{self-autonomous}, which 
means that any four-fold self-joining which is
pairwise independent is the product joining. 

It turns 
out that all three formulations of the PID problem 
are equivalent. We omit the details but mention that 
the verification of this claim is an easy exercise 
combining some of the arguments in 
\cite[p. 72,73]{king_order_4_implies_infinite} with 
some of those in Section \ref{PID section 3}.

As to 
the importance of this problem, King writes ``The 
hope is to put ourselves out of business with a 
negative answer\footnote{In King's formulation of the 
question it is a `positive' answer.}. Then...2-fold 
minimal self-joinings, simplicity and disjointness 
would imply their infinite order counterparts.''    
\end{remark}

Recall Question 
\ref{weak mixing disjoint factor_intro} which asks 
whether the self-joinings of a weakly mixing and zero 
entropy system can generate so much structure as to 
see a factor which is disjoint from the original 
system, while also weakly mixing and zero entropy. 
Although seemingly far-fetched, we ask whether a 
trivial self-joining, that is, a product measure, is 
already enough to accomplish this.

\begin{question}\label{weak mixing disjoint factor product joining}
Can we find a weakly mixing and zero entropy system $T$
for which $(T^{\otimes\N},\mu^{\otimes \N})$ admits a weakly 
mixing and zero entropy factor $S$ that is disjoint 
from $T$?      
\end{question}

A stronger version of Question 
\ref{weak mixing disjoint factor product joining}, 
which could be equivalent to it -- although this we 
cannot determine -- restricts the previous to two-fold 
direct products.
\begin{question}\label{weak mixing disjoint factor 2-product}
Can we find weak mixing and zero entropy systems $T,S$ 
such that $T\perp S$, but $S$ is a factor of $T\times T$? 
\end{question}

Notice that a positive answer to Question \ref{weak mixing disjoint factor 2-product} would trivially imply a positive answer to Question \ref{Problem B for weak mixing} as well. 

One more question that is 
related to the ones 
mentioned thus far is whether disjoint systems can 
have isomorphic direct products. Notice how an 
example such as this would readily answer Question 
\ref{weak mixing disjoint factor 2-product} in 
the positive, too. 

\begin{question}\label{disjoint with isomorphic products}
Can $T\perp S$, but $T\times T \cong S\times S$?    
\end{question}

\begin{remark*}
If two systems $T,S$ satisfying the 
conditions of Question 
\ref{disjoint with isomorphic products} exist, then 
they both have to be weakly mixing and have zero entropy.    
\end{remark*}

In passing, we notice that if $T,S$ as in Question 
\ref{disjoint with isomorphic products} exist, then they are in particular not isomorphic and thus one may ask the following (this is a well-studied problem sometimes referred to as `Thouvenot's isomorphism 
problem', see e.g., \cite{Ryzhikov_2}). 

\begin{question}\label{non-isomoprhic with isomorphic products}
Do there exist (weakly mixing) systems $T,S$ such that $T\times T \cong S\times S$ but $T\not\cong S$?    
\end{question}

Returning to Question \ref{weak mixing disjoint factor 2-product}, it might well be that its conclusion is too strong. So, we ask for the following weaker version. 

\begin{question}\label{disjoint systems with non-disjointness from product}
Can we find weak mixing and zero entropy systems $T,S$ 
such that $T\perp S$, but $S\not \perp T\times T$?
\end{question}

Finally, if the answer to Question \ref{Problem B for weak mixing} is yes, we can 
also hope for the following stronger version.  

\begin{question}\label{Problem B for weak mixing with factor}
Do there exist weakly mixing and zero entropy systems $X,Y_1,Y_2$ such that $X\perp Y_1$ and $X\perp Y_2$, but $X$ is a factor of $Y_1\times Y_2$?   
\end{question}

The analogue of this question for general systems has 
a positive answer if one considers three rotations $R_{\alpha},R_{\beta},R_{\alpha+\beta}$, where $\alpha,\beta$ are rationally independent elements.

\subsection{Some weaker questions with non-trivial 
joinings}\label{PID section 2}

Our inability to answer all these questions -- some of 
which are old and several people have thought about -- 
highlights, among other things, how limited our  
insight into the behaviour of joinings for weakly 
mixing and zero entropy systems is. In particular, it 
is worth mentioning some variations of some of the 
previous questions, which may not directly imply an 
answer to Question \ref{PID question}, but which still 
fit into the general framework under consideration.

\begin{question}\label{T factor J(S,R)}
Do there exist weakly mixing and zero entropy systems 
$T,S,R$, such that $T\perp S$ and $T\perp R$, but $T$ 
is a factor of some joining $(S\times R,\lambda)$?     
\end{question}

\begin{question}\label{T non-disjoint J(S,R)}
Do there exist weakly mixing and zero entropy systems 
$T,S,R$, such that $T\perp S$ and $T\perp R$, but $T\not \perp J(S,R)$?     
\end{question}

At this point, recall Question \ref{weak mixing disjoint factor_intro}, which is a weakening of both Question \ref{Problem B for weak mixing with factor} and Question \ref{weak mixing disjoint factor product joining}.

\begin{question}[cf. Question \ref{weak mixing disjoint factor_intro}]\label{T factor J(S)}
Do there exist weakly mixing and zero entropy systems 
$T,S$, such that $T\perp S$, but $T$ 
is a factor of some joining in $J_{\infty}(S)$?  
\end{question}

\begin{question}\label{T non-disjoint J(S)}
Do there exist weakly mixing and zero entropy systems 
$T,S$, such that $T\perp S$, but $T\not \perp J_2(S)$? What about $T\not \perp J_{\infty}(S)$?     
\end{question}

\begin{remark}\label{same versions remark}
Perhaps surprisingly, it turns out that the second part of Question \ref{T non-disjoint J(S)} is equivalent to the first. This is shown in the next section.
\end{remark}

\subsection{Proofs of implications}\label{PID section 3}

In the following diagram we collect some of the 
implications between 
some of the aforementioned questions. 
For all the implications we assume a positive answer 
to every stated question. So the diagram should be 
interpreted as saying that a positive answer to 
Question X implies a positive answer to Question Y. 
With red arrows we highlight the non-trivial 
implications and we focus on their proof in this 
section.

\begin{remark*}
It is not clear if a consensus exists 
regarding what the answer to Question \ref{PID question} should be in particular. At present, our analysis leads us to 
conjecture that Question \ref{T non-disjoint J(S,R)}, 
and its equivalent questions, admit positive answers. 
We are also inclined to believe that Questions \ref{T factor J(S,R)}, \ref{disjoint systems with non-disjointness from product}, and thus everything that 
follows from them according to the diagram, admit 
positive answers. For the rest, we cannot confidently 
guess what the expected answer should be. 
\end{remark*}

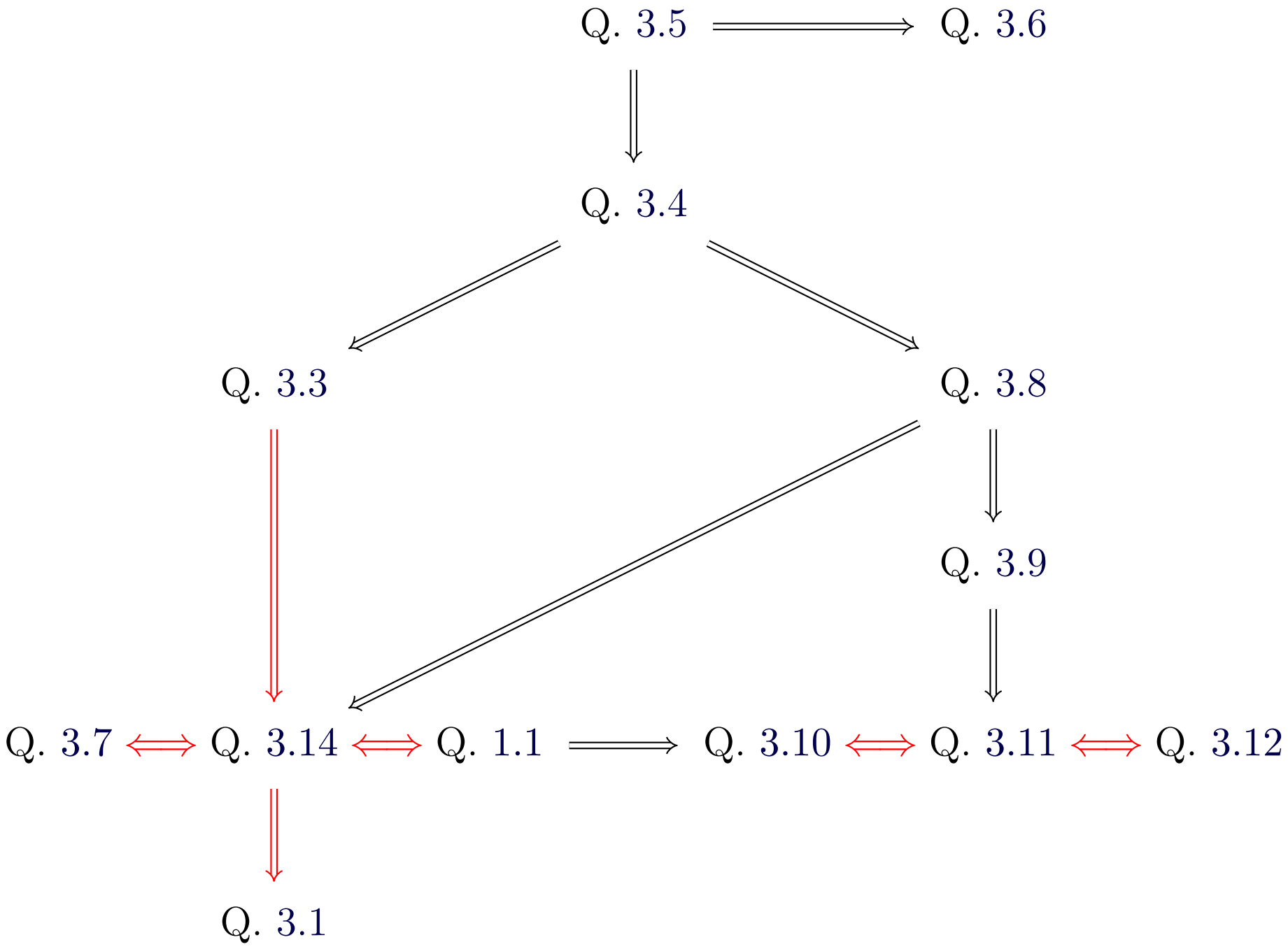
\begin{figure}[htbp]
\centering
\begin{tikzpicture}[>=implies]

\tikzset{imp/.style={
    double,
    double distance=1.2pt,
    ->,
    shorten >=3pt,
    shorten <=3pt
}}

\node (a) at (0,0)       {Q. \ref{disjoint with isomorphic products}};
\node (b) at (3.4,0)     {Q. \ref{non-isomoprhic with isomorphic products}};
\node (c) at (0,-1.7)    {Q. \ref{weak mixing disjoint factor 2-product}};
\node (e) at (-3.4,-3.4) {Q. \ref{weak mixing disjoint factor product joining}};
\node (f) at (3.4,-3.4)  {Q. \ref{Problem B for weak mixing with factor}};
\node (g) at (3.4,-5.1)  {Q. \ref{T factor J(S,R)}};

\node (h) at (-3.4,-6.8)
    {Q. $\ref{disjoint systems with non-disjointness from product} \textcolor{red}{\iff} \text{Q. }\ref{disjoint systems with non-disjointness from infinite product} \textcolor{red}{\iff} 
    \text{Q. } \ref{Problem B for weak mixing}$};

\node (i) at (3.4,-6.8)
    {Q. $\ref{T non-disjoint J(S,R)} \textcolor{red}{\iff} \text{Q. } \ref{T factor J(S)} \textcolor{red}{\iff} \text{Q. } \ref{T non-disjoint J(S)}$};

\node (j) at (-3.4,-8.5) {Q. \ref{PID question}};

\draw[imp] (a) -- (b);
\draw[imp] (a) -- (c);
\draw[imp] (c) -- (e);
\draw[imp] (c) -- (f);
\draw[imp,draw=red] (e) -- (h);
\draw[imp] (f) -- (h);
\draw[imp] (h) -- (i);
\draw[imp] (f) -- (g);
\draw[imp] (g) -- (i);
\draw[imp,draw=red] (h) -- (j);

\end{tikzpicture}
\caption{All implications hold under positive answers 
to the respective questions. With red arrows we 
denote the non-trivial implications.}
\label{fig:implications}
\end{figure}

We now turn to the proofs of the non-trivial 
implications in the diagram. 

\begin{proof}[Proof that Question \ref{weak mixing disjoint factor product joining} implies Question \ref{disjoint systems with non-disjointness from product}.]
Suppose $T,S$ are weakly mixing and zero entropy 
systems which are disjoint, and that 
$(T^{\N},\mu^{\otimes \N})$ contains $S$ as its
factor.       

We first claim that there must exist $n\in \N$ such 
that $T^{\otimes n}\not \perp S$, that is, 
$(T^{\otimes n},\mu^{\otimes n})$ is not disjoint from $S$. 
Assuming the claim, the result follows at once by 
letting $n_0$ be the minimum number with this 
property, for it is evident that $T^{\otimes n_0-1}$ is 
weakly mixing and has zero entropy, $T^{\otimes n_0-1}\perp S$ and $T^{\otimes n_0-1}\times T^{\otimes n_0-1} \not \perp S$. 

To prove the claim, we assume for contradiction that 
$T^{\otimes n}\perp S$ for all $n\in \N$. Since $S$ is a factor 
of $T^{\otimes \N}$ we may consider the relatively 
independent joining of $T^{\otimes \N}$ with $S$ over their 
common factor $S$, namely 
$\lambda=\mu^{\otimes \N}\otimes_S \nu$. Then, for any 
$f\in L^{\infty}(\mu^{\otimes \N})$ and $g\in L^{\infty}(\nu)$, we have  
$$\int f\otimes g\ d\lambda = \int \mathbb{E}_{\mu^{\otimes \N}}[f|Y](y) \mathbb{E}_{\nu}[g|Y](y)\ d\nu(y).$$
By the martingale convergence theorem, if 
$f_n=\mathbb{E}_{\mu^{\otimes \N}}[f|X^{\otimes n}]$, then
we have that 
$$\int f\otimes g\ d\lambda = \lim_{n\to \infty}\int \mathbb{E}_{\mu^{\otimes \N}}[f_n|Y](y) \mathbb{E}_{\nu}[g|Y](y)\ d\nu(y).$$
Now, the disjointness of $\mu^{\otimes n}$ and $\nu$, gives that
$$\int f\otimes g\ d\lambda = \lim_{n\to \infty} \left(\int f\ d\mu^{\otimes n}\right) \cdot \left(\int g\ d\nu\right)=\int f \otimes g\ d(\mu^{\otimes \N}\otimes \nu).$$
This would imply that $\lambda=\mu^{\otimes \N}\otimes \nu$, which cannot happen since $S$ is a non-trivial factor of $T^{\otimes \N}$. 
\end{proof}

We remark that all we used was that $T^{\otimes \N}\not \perp S$, and not the full strength of our assumption that $S$ is a factor of $T^{\otimes \N}\not \perp S$. This shows that Question \ref{disjoint systems with non-disjointness from product} is equivalent to the following: 

\begin{question}\label{disjoint systems with non-disjointness from infinite product}
Can we find weak mixing and zero entropy systems $T,S$ 
such that $T\perp S$, but $S\not \perp (T^{\otimes \N})$?  
\end{question}

Since it is clear that Question \ref{disjoint systems with non-disjointness from product} implies Question 
\ref{Problem B for weak mixing} we prove the reverse implication. 

\begin{proof}[Proof that Question \ref{Problem B for weak mixing} implies Question \ref{disjoint systems with non-disjointness from product}.]
We will use \cite[Lemma 4]{thouvenot_survey} from which it can be deduced that two systems $(X,\mu,T)$ and $(Y,\nu,S)$ are disjoint if and only if for every 
$\lambda \in J(T,S)$ it holds that $(\pi_{X,X})_{*}\lambda \otimes_{Y} \lambda=\mu \otimes \mu$.

Suppose $(X,\mu,T),(Y,\nu,S), (Z,m,R)$ are weakly mixing and zero entropy
systems with $T\perp S$ and $T\perp R$, but 
$T\not\perp (S\times R)$. This implies 
that $(T\times R) \not \perp S$, due to the disjointness of $T$ and $R$. 

Applying the aforementioned lemma, we may thus find 
$\lambda\in J(T, R\times S)$, which can be viewed as a joining of $\lambda\in J(T\times R, S)$,
such that (after permuting the coordinates) the projection $(\pi_{X\times X\times Z\times Z})_{*}\lambda \otimes_{Y} \lambda$ is a non-trivial joining of $T\times T$ and $R\times R$. The fact that the projections $(\pi_{X\times X})_{*}\lambda \otimes_{Y} \lambda$ and $(\pi_{Z\times Z})_{*}\lambda \otimes_{Y} \lambda$ are equal to $\mu\otimes \mu$ and $m\otimes m$, respectively, follows from the disjointness of $T$ with $R$ and the fact that $\lambda_{Y\times Z}=m\otimes \nu$. 

In particular, we have shown that $(T\times T)\not \perp (R\times R)$. Hence, if $(T\times T)\perp R$, the result follows. Otherwise, $T\perp R$ and $(T\times T)\not\perp R$, and so the result follows in this case too. 

\end{proof}

We next prove the implication between Question 
\ref{disjoint systems with non-disjointness from product} and the PID problem.

\begin{proof}[Proof that Question \ref{disjoint systems with non-disjointness from product} implies Question \ref{PID question}.]
Suppose $(X,\mu,T)$, $(Y,\nu,S)$ are weakly mixing 
and zero entropy systems such that $T\perp S$, but 
$S\not\perp (T\times T)$. Let $\rho\in J(T\times T,S)$ 
be a non-trivial joining. The system $(Z,m,R)$ with $Z=X\times Y$, $m=\mu\otimes\nu$ and $R=T\times S$ is weakly mixing and has zero entropy. We can then 
consider the three-fold joining $\lambda\in J_3(R)$ 
defined via
$$\lambda(A_1\times B_1\times A_2\times B_2\times A_3\times B_3)=\rho(A_1\times A_2\times B_3)(\mu\otimes \nu \otimes \nu)(A_3\times B_1\times B_2),$$
for $A_1,A_2,A_3\in \mathcal{B}(X)$ and 
$B_1,B_2,B_3\in \mathcal{B}(Y)$. Clearly, $\lambda$ is a non-trivial three-fold self-joining of $R$, from the choice of $\rho$. It is also not difficult to check that it is pairwise independent; for example,
$$\lambda(A_1\times B_1\times X\times Y\times A_3\times B_3)=\rho(A_1\times X\times B_3)\nu(B_1)\mu(A_3)$$
and by the disjointness of $T$ and $S$ the latter becomes 
$$\mu(A_1)\nu(B_3)\nu(B_1)\mu(A_3)=(\mu\otimes \nu)(A_1\times B_1)(\mu\otimes \nu)(A_3\times B_3).$$
\end{proof}

Finally, we prove the other equivalences in the diagram. 

\begin{proof}[Proof that Questions \ref{T non-disjoint J(S,R)} and \ref{T non-disjoint J(S)} are equivalent.]  
Clearly Question \ref{T non-disjoint J(S)} implies Question \ref{T non-disjoint J(S,R)} and the converse is similar to the proof that Question \ref{Problem B for weak mixing} implies Question \ref{disjoint systems with non-disjointness from product}. 

Indeed, first notice that if $T\perp S$ and $T\perp R$, but $T\not\perp J(S,R)$, then there is some joining $\lambda\in J(S,R)$ and some non-trivial joining $\rho$ of $\mu$ and $\lambda$. But the disjointness of $T$ and $R$ applied to $\rho$ gives that $(T\times R) \not \perp S$. We will use this to show that $(T\times T)\not\perp (R\times R,\sigma)$, where $\sigma=(\pi_{Z\times Z})_{*}\rho \otimes_Y\rho$ and the proof will be complete by considering two cases as in the proof that Question \ref{Problem B for weak mixing} implies Question \ref{disjoint systems with non-disjointness from product}. 

Suppose that $(T\times T)\perp (R\times R,\sigma)$. Then, in particular, we would have $\rho \otimes_Y \rho=\mu\otimes \mu\otimes \sigma$, when the relatively independent joining is viewed as a measure on $(X\times X)\times (Z\times Z)$. But this would in turn imply that 
$$\int_Y \left(\mathbb{E}_{\rho}[f\otimes g|
Y]\right)^2\ d\nu=\left(\int_X f\ d\mu\right)^2\left( \int_{Z\times Z}g\otimes g\ d\sigma \right),$$
for any $f\in L^2(X,\mu)$ and $g\in L^2(Z,m)$. However, this implies that (to see this first assume $\int_X f\ d\mu=0$ and then decompose $f=(f-\int f\ d\mu)+\int f\ d\mu$)
$$\mathbb{E}_{\rho}[f\otimes g|Y]=\left(\int_X f\ d\mu\right) \mathbb{E}_{\rho}[g|Y]\ \text{$\nu$-almost everywhere},$$
which means that $\rho=\mu\otimes \lambda$, a contradiction. 
\end{proof}

\begin{proof}[Proof that Questions \ref{T factor J(S)} and \ref{T non-disjoint J(S)} are equivalent.]

For the forward implication, suppose $T,S$ are weakly 
mixing and zero entropy systems such that $T\perp S$, 
but $T$ is a factor of some joining $\lambda\in J_{\infty}(S)$. As in the proof of the fact that Question \ref{weak mixing disjoint factor product joining} implies Question \ref{disjoint systems with non-disjointness from product}, let $n\in \N$ be the minimum integer for which $T\not \perp (S^{\otimes n},\lambda_n)$, where $\lambda_n\in J_n(S)$. 

We can view $\lambda_n$ as a joining of $S^{\otimes n-1}$ with $S$ and observe that by our choice of $n$, it holds that $T\perp S$, $T\perp S^{\otimes n-1}$. Repeating the previous proof (namely that Questions \ref{T non-disjoint J(S,R)} and \ref{T non-disjoint J(S)} are equivalent), we deduce that $(T\times T)\not \perp (S\times S,\sigma)$, for some joining $\sigma\in J_2(S)$. But then, either $(T\times T)\perp S$ or not, and in either case the proof is complete.

Finally, we show that Question \ref{T non-disjoint J(S)} implies \ref{T factor J(S)}. If $T\not\perp J_2(S)$, there is some $2$-fold joining $\rho\in J_2(S)$, such that $T\not\perp (S\times S,\rho)$. By the fundamental lemma of non-disjointness, Theorem \ref{non-disjointness theorem}, there is a non-trivial common factor $R$ between $T$ and some countable self-joining of $(S\times S,\rho)$. Now, $R$ is weakly mixing and zero entropy as $R$ is a factor of $T$. The same fact implies that $R\perp T$, by \cite[Proposition I.1]{Fur_67}. It is easy to verify that a countable self-joining of $(S\times S,\rho)$ is a countable self-joining of $S$ itself, and thus the proof is complete. Observe also that essentially the same argument proves the claim in Remark \ref{same versions remark}.
\end{proof}

\section{Connection to double-disjointness}\label{connection to double_disjointness}

In \cite{double_disjointness}, while studying a 
classical \textit{filtering problem} in probability 
theory, the authors introduced the notion of 
\textit{double-disjointness} for measure-preserving 
systems. According to \cite[Section 2]{double_disjointness}, a system $T$ is doubly 
disjoint from a system $S$, if any 2-fold 
self-joining of $T$ is disjoint from $S$. 

One can accordingly define $k$-fold disjointness by 
demanding any $k$-fold self-joining to be disjoint 
from the other system, and countable disjointness in 
the obvious manner. It should be clear that countable 
disjointness of $T$ from $S$ implies that the maximal 
$T$-factor of $S$ is trivial, that is, 
$\mathcal{F}_T(S)=\{\text{Id}\}$. Indeed, any common 
factor between a countable self-joining $\lambda$ of 
$T$ with $S$ would imply non-disjointness of 
$\lambda$ and $S$. 
Somewhat unexpectedly, the converse also holds. 

\begin{proposition}\label{t-factor and countable disjointness}
If $\mathcal{F}_T(S)=\{\text{Id}\}$, then $T$ 
is countably disjoint from $S$. 
\end{proposition}

\begin{proof}
Assume $\mathcal{F}_T(S)=\{\text{Id}\}$ but $T$ is
not countably disjoint from $S$, and let $\lambda$ be 
a countable self-joining of $T$ which is not disjoint 
from $S$.

But the fundamental lemma of non-disjointness 
(Theorem \ref{non-disjointness theorem}) then 
guarantees a common factor between $S$ and a 
countable self-joining of $(T^{\infty},\lambda)$. 
This leads to a contradiction, since a countable self-
joining of a countable self-joining of $T$ is again a 
countable self-joining of $T$.
\end{proof}

In their paper \cite{double_disjointness}, 
Furstenberg, Peres, and Weiss provide an example of 
two disjoint systems neither of which is double 
disjoint from the other. From a careful analysis of 
their argument 
(\cite[Example 2]{double_disjointness}), it follows 
that their construction actually provides an answer 
to Question \ref{de la rue question}. But since one 
of their systems is a product of a Bernoulli shift 
with a finite rotation, and therefore has positive 
entropy, this example is not as satisfying as Theorem
\ref{0 entropy non-trivial F_S(T), F_T(S)_intro}. 
Moreover, the construction relies on a modification 
of Chacon's transformation, which probably cannot 
provide examples in the generality that the 
techniques of Section \ref{main proofs} allows.  

Regardless, the following question from 
\cite{double_disjointness} seems to be open. 

\begin{question}[cf. {\cite[Question, p.458]{double_disjointness}}]\label{2 vs 3 disjointness}
If $T$ is doubly disjoint from $S$, is it necessarily 
triply disjoint from it?    
\end{question}

We believe the answer to Question \ref{2 vs 3 disjointness} is negative, and we lay out a possible route for this below. A partial answer to this question has been provided in \cite{Rokhlin_extensions}, where the authors establish its validity for a special class of systems.

These arguments are based on those of Section \ref{main proofs}. We also observe that in
view of Proposition \ref{t-factor and countable disjointness}, the latter question is related to 
asking whether countably infinite self-joinings are 
really necessary in the fundamental lemma of 
non-disjointness.  

\begin{proposition}\label{criterion for k-fold disjointness}
Suppose $T$ is weakly mixing. For $m,n\in \N$ we have 
that $T$ is $m$-fold disjoint from the rotation on 
$n$ points if and only if $J_m(T)=J_m(T^n)$.
\end{proposition}

Before proving Proposition \ref{criterion for k-fold disjointness} we remark how it could be used to provide an example of systems $T,S$ where $T$ is doubly disjoint from $S$ but not triply disjoint from it. 

\begin{proposition}
Suppose there is a weakly mixing system $T$ such that $J_2(T)=J_2(T^n)$ but $J_3(T) \neq J_3(T^n)$, for some $n\in \N$. Then, $T$ is doubly but not triply disjoint from the rotation on $n$ points.     
\end{proposition}

We now present the proof of Proposition \ref{criterion for k-fold disjointness}. Notice that the weak mixing assumption is superfluous, as all we  use is that $T^n$ is ergodic. 

\begin{proof}[Proof of Proposition \ref{criterion for k-fold disjointness}]
One direction proceeds just like the proof of Theorem 
\ref{criteria for rotation factors_intro}. Indeed, 
given $\rho \in J_m(T^n)\setminus J_m(T)$ ergodic, 
one considers the non-trivial $m$-fold joining 
$$\lambda=\frac{1}{n}\sum_{i=0}^{n-1} (T_{*}^{\otimes m})^i\rho \otimes \delta_i$$
of the $m$-fold self-joining of $T$ given by $(X^m,\frac{1}{n}\sum_{i=0}^{n-1} (T_{*}^{\otimes m})^i\rho, T^{\otimes m})$ and the rotation on $n$ points $(\{1,\ldots,n\},R,u_n)$. 

For the converse, let $\rho$ be an $m$-fold 
self-joining of $T^n$ and consider some joining of 
$(X^m,\rho,T^{\otimes m})$ with the rotation on $n$ 
points, denoted by $\lambda$. One can disintegrate $\lambda$ as
$$\lambda=\frac{1}{n}\sum_{i=0}^{n-1} \rho_i \otimes \delta_i,$$
where $\rho_i$ is the projection onto $X^m$ of $\lambda{{|}_{X^m\times \{i\}}}$. Then, $(T^{\otimes m})_{*}\rho_i=\rho_{i+1}$ so that each $\rho_i$ is a $(T^{\otimes m})^n$-invariant measure and hence each coordinate $\rho_{i,j}$, for $j=1,\ldots,m$ is $T^n$-invariant. In addition, 
$$\frac{1}{n}\sum_{i=0}^{n-1}\rho_{i,j}=\mu,$$
for each $j=1,\ldots,m$, and hence by the ergodicity 
of $(X,\mu,T^n)$, it follows that $\rho_{i,j}=\mu$, for each $i=0,1,\ldots,n-1$ and for each $j=1,\ldots,m$.

It follows that $\rho_i\in J_m(T^n)$ and thus by assumption, $\rho_i\in J_m(T)$ for each $j=0,1,\ldots,n-1$. This in turn implies that all $\rho_i$ are equal to $\rho$, which means that $\lambda=\rho \otimes u_{n}$.
\end{proof}



\begin{thebibliography}{9}

\bibitem{Rokhlin_extensions_2} T. Austin, and M. Lemańczyk. Relatively finite measure-preserving extensions and lifting multipliers by Rokhlin cocycles. {\em J. fixed point theory appl.} 6, 115 (2009)


\bibitem{Rokhlin_extensions_3} A. I. Danilenko, and M. Lemańczyk. A class of multipliers for $\mathcal{W}^{\perp}$. {\em Israel J. Math.} 148, 137–168 (2005)

\bibitem{Fur_67} H. Furstenberg. Disjointness in ergodic theory, minimal sets, and a problem in diophantine approximation. {\em Math. Systems Theory} 1, 1–49 (1967)


\bibitem{double_disjointness} H. Furstenberg, Y. Peres, and B. Weiss. Perfect filtering and double disjointness. {\em Annales de l'I.H.P. Probabilités et statistiques,} Volume 31 (1995) no. 3, pp. 453-465.

\bibitem{fur_weiss_mildmixing} H. Furstenberg, and B. Weiss. The finite multipliers of infinite ergodic transformations. {\em Struc. Attract. dyn. Syst., Proc.,} North Dakota
State Univ. 1977, Lect. Notes Math. 668, 127-132 (1978)., 1978. 

\bibitem{quasifactors} S. Glasner. Quasi-factors in ergodic theory. {\em Israel J. Math.} 45(1983), 198-208

\bibitem{GlaThouWeiss_2000} E. Glasner, J-P. Thouvenot, and B. Weiss. Entropy theory without a past. {\em Ergod. Th. and Dynam. Sys.} 20 (2000), 1355–1370.


\bibitem{quasifactors_2} E. Glasner, and B. Weiss. Quasifactors of ergodic systems with positive entropy. {\em Israel J. Math.} 134, 363–380 (2003)


\bibitem{Glasner_Weiss} E. Glasner, B. Weiss. A generic distal tower of arbitrary countable height over an arbitrary infinite ergodic system. {\em J. of Modern Dynamics}, 2021, 17: 435-463.


\bibitem{Halmos} P. Halmos. Lectures on Ergodic Theory. {\em Chelsea Publishing Co.}, New York, 
1956. 

\bibitem{Host} B. Host. Mixing of all orders and pairwise independent joinings of systems with singular spectrum. {\em Israel J.
Math.} 76 (1991), no. 3, 289–298.

\bibitem{del_junco_1} A. del Junco. A family of counterexamples in ergodic theory. {\em Israel J. Math. 44} (1983), 160-188

\bibitem{del Junco_Rudolph} A. del Junco, and D. Rudolph. On ergodic actions whose self joinings are graphs, {\em Ergod. Th. and Dynam. Sys.} 7 (1987), 531-557.

\bibitem{Kalikow} S. Kalikow. Twofold mixing implies threefold mixing for rank one 
transfor-mations. {\em Ergod. Th. and Dynam. Sys.} 4 (1984), 237-259.

\bibitem{king_order_4_implies_infinite} J. L. King. Ergodic properties where order 4 implies infinite order. {\em Israel J. Math.} 80 (1992),
65–86.

\bibitem{Kousek} I. Kousek. Disjointness in ergodic 
theory and lack of common factors (extended version). 
https://warwick.ac.uk/fac/sci/maths/people/staff/kousek/


\bibitem{Rokhlin_extensions} M. Lema\'nczyk, and F. Parreau. Rokhlin extensions and lifting disjointness. {\em Ergod. Th. and Dynam. Sys.} 23 (2003), 1525–1550.

\bibitem{LemParThou_2000}M. Lema\'nczyk, F. Parreau, and J.P. Thouvenot. Gaussian automorphisms whose
ergodic self-joinings are Gaussian. {\em Fundamenta Mathematicae} \textbf{164} (2000), 253–293.

\bibitem{weak_disjointness} E. Lesigne, B. Rittaud, 
and T. de la Rue. Weak disjointness of measure 
preserving dynamical systems. {\em Ergod. Th. and Dynam. Sys.} 23 (2003), 1173–1198.

\bibitem{Rokhlin} V. Rokhlin. On endomorphisms of compact commutative groups. {\em Izv. Akazi. 
Nauk SSSR} 13 (1949), 329-340.

\bibitem{Rudolph_MSJ} D. J. Rudolph. An example of a measure preserving map with minimal self-joinings, and applications. {\em J. Anal. Math.} 35, 97–122 (1979)

\bibitem{delaRue_survey} T. de la Rue. An introduction to joinings in ergodic theory. {\em Discrete and Continuous Dynamical Systems} 2006, 15(1): 121-142. 

\bibitem{Ryzhikov_2} V. V. Ryzhikov. Thouvenot’s Isomorphism Problem for Tensor Powers of Ergodic Flows. {\em Math Notes 104, 900–904} (2018).

\bibitem{Ryzhikov} V. V. Ryzhikov. Multiple mixing, 75 years of Rokhlin’s problem. 
Preprint, arXiv:2411.07234.

\bibitem{thouvenot_survey} J-P. Thouvenot. Some properties and applications of joinings in ergodic theory. {\em Ergodic theory and its connections with harmonic analysis (Alexandria, 1993), London Math. Soc. Lecture Note Ser., vol. 205, Cambridge Univ. Press, Cambridge}, 1995, pp. 207–235.

\bibitem{veech} W. A. Veech. A criterion for a process to be prime. {\em Monatshefte Math. 94} (1982), 335-341

\end{thebibliography}
\end{document}